\documentclass[11pt,letterpaper,reqno]{amsart}
\usepackage[T1]{fontenc}
\usepackage{lmodern}
\usepackage{amssymb}
\usepackage{microtype}
\DeclareMicrotypeSet*[expansion]{roman}{encoding=T1,family=rm*}
\usepackage{tikz-cd}
\usepackage[letterpaper,textwidth=6.28in,textheight=9.20in,centering]{geometry}
\usepackage[hidelinks,bookmarksnumbered]{hyperref}

\numberwithin{equation}{section}
\newtheorem{theorem}{Theorem}
\newtheorem{proposition}{Proposition}[section]
\renewcommand{\theproposition}{\ifnum\value{subsection}>0 \thesubsection\else \thesection\fi.\arabic{proposition}}
\makeatletter
\@addtoreset{proposition}{subsection}
\makeatother
\newtheorem{corollary}[proposition]{Corollary}
\newtheorem{lemma}[proposition]{Lemma}
\theoremstyle{definition}
\newtheorem{definition}[proposition]{Definition}
\theoremstyle{remark}
\newtheorem*{remark}{Remark}

\title[Volumes of foliations induced by hyperelliptic fibrations]%
{The volume of foliations induced by\\hyperelliptic fibrations}
\author{Xin L\"u and Jinhao Zhang}
\hypersetup{
  pdftitle={The volume of foliations induced by hyperelliptic fibrations},
  pdfauthor={Xin L\"u and Jinhao Zhang}
}

\begin{document}

\begin{abstract}
We prove the sharp lower bound $\operatorname{vol}(\mathcal F)\ge 1/15$
for foliations $\mathcal F$ of general type induced by hyperelliptic
fibrations. Moreover, equality holds only when the genus of a general
leaf is two. The main idea is to study Olver's signature map at the
branch points of the hyperelliptic covering.
\end{abstract}

\maketitle

\section{Introduction}

We work over the field of complex numbers $\mathbb C$. The main purpose
of this paper is to determine the sharp lower bound on the volume
of a foliation of general type induced by a hyperelliptic fibration.
We will show that this bound is independent of the genus of a general
fiber and is attained in genus two.

One of the fundamental problems in the classification of algebraic
surfaces of general type is to find the possible restrictions on
their numerical invariants. For instance, let $S$ be a minimal
surface of general type. Since its volume is nothing but $K_S^2$,
the classical Noether inequality gives
\[
 \operatorname{vol}(S)=K_S^2\ge 2p_g(S)-4.
\]
On the other hand, $K_S^2$ is a positive integer. Hence we always
have $\operatorname{vol}(S)\ge1$, independently of $p_g(S)$.

For a smooth projective variety $X$ of general type of dimension
$n\ge3$, the volume of $X$ need not be an integer.
By the work of Hacon--McKernan, Takayama and Tsuji
\cite{HM06,Tak06,Tsu07}, there exists a positive integer $m_n$
depending only on $n$ such that the pluricanonical map associated
to $|mK_X|$ is birational onto its image for any $m\ge m_n$.
In particular, the volume of $X$ admits a positive lower bound
depending only on $n$. More generally, Hacon--McKernan--Xu
\cite[Theorem~1.3]{HMX14} proved that the volumes of log canonical
varieties of a fixed dimension satisfy the descending chain condition.

It is natural to consider the same problem for foliated surfaces.
Let $(S,\mathcal F)$ be a foliated surface, where $S$ is a smooth
projective surface and $\mathcal F$ is a foliation on $S$. In the
birational classification of foliated surfaces developed by Brunella
\cite{Bru04}, McQuillan \cite{McQ08} and others, the canonical divisor
$K_{\mathcal F}$ plays a role similar to that of $K_S$ in the
classification of algebraic surfaces. The geometric genus and the
volume of $\mathcal F$ are two birational invariants defined as follows.
Let $(X,\mathcal G)$ be a reduced model of $(S,\mathcal F)$. Then
\[
 p_g(\mathcal F)=\dim H^0(X,K_{\mathcal G}),\qquad
 \operatorname{vol}(\mathcal F)=\limsup_{m\to\infty}
 \frac{\dim H^0(X,mK_{\mathcal G})}{m^2/2}.
\]
We say that $\mathcal F$ is of general type if
$\operatorname{vol}(\mathcal F)>0$. In this case, let
$K_{\mathcal G}=P+N$ be the Zariski decomposition. Then
$\operatorname{vol}(\mathcal F)=P^2$, which may be a fraction even
though $X$ is smooth.

Hacon--Langer \cite[Question~0.4]{HL21} asked whether the set of
volumes of canonical models of foliated surfaces of general type is
well ordered and, in particular, whether it has a positive minimum.
Cascini \cite[\S3]{Cas21} considered the analogous problem for
foliations of fixed rank on varieties of fixed dimension. We are
interested in the following question.

\smallskip
\noindent\textbf{Question.}
\emph{Does there exist a positive number $\epsilon$ such that
$\operatorname{vol}(\mathcal F)\ge\epsilon$ for any foliation
$\mathcal F$ of general type on a smooth projective surface?}
\smallskip

The argument using pluricanonical maps for varieties of general
type does not apply to foliated surfaces. In fact, for any positive
integer $m$, the first author \cite{Lu25} constructed a foliated
surface of general type for which $|mK_{\mathcal F}|$ does not
define a birational map.

Motivated by the classical Noether inequality, L\"u--Tan
\cite[Theorem~1.9 and Corollary~1.11]{LT24} studied the canonical
maps of foliated surfaces of general type and established three
Noether-type inequalities. As an application, they proved that
\[
 \operatorname{vol}(\mathcal F)\ge\frac12,\qquad
 \text{if }p_g(\mathcal F)\ge2.
\]
When $p_g(\mathcal F)=1$, the canonical map is constant and there
is a unique effective canonical divisor on a reduced model. By studying
the intersections of its components with the nef part of the Zariski
decomposition, Guo--Hu--L\"u
\cite[Theorem~1.1]{GHL26} obtained the sharp lower bound
\[
 \operatorname{vol}(\mathcal F)\ge\frac16,\qquad
 \text{if }p_g(\mathcal F)>0.
\]
Hence it remains to consider the case where $p_g(\mathcal F)=0$.

In this paper we are mainly concerned with algebraically integrable
foliations, i.e., foliations admitting a rational first integral.
Up to birational equivalence, such a foliation of general type is
induced by a non-isotrivial fibration $f\colon S\to B$ of genus
$g\ge2$. Here and throughout, a fibration is a surjective morphism
with connected fibers from a smooth projective surface to a smooth
projective curve. By \cite[Corollary~1.4]{GHL26}, if $S$ is irregular and
$0<\operatorname{vol}(\mathcal F)<1/6$, then $\mathcal F$ is induced
by the Albanese fibration of $S$. Moreover, the existence of a uniform
positive lower bound in the algebraically integrable case is equivalent
to that for foliations of general type on irregular surfaces
\cite[\S6.4]{GHL26}.

Suppose that $\mathcal F$ is induced by $f$. If we fix the genus
$g$ of a general fiber, the existence of a positive lower bound
follows from the work of Pereira--Svaldi \cite[Proposition~5.3]{PS19}.
Indeed, on a relatively minimal model of $(S,\mathcal F)$, write
$K_{\mathcal F}=P+N$ for its Zariski decomposition. The index
$i(\mathcal F)$, the least positive integer for which $i(\mathcal F)P$
is integral, is bounded from above in terms of $g$. Since $P\cdot N=0$,
we have
\[
 i(\mathcal F)\operatorname{vol}(\mathcal F)
   =\bigl(i(\mathcal F)P\bigr)\cdot K_{\mathcal F}\in\mathbb Z_{>0}.
\]
More precisely, Guo--Hu--L\"u \cite[Proposition~6.3]{GHL26} proved that
\[
 \ell_g\operatorname{vol}(\mathcal F)\in\mathbb Z_{>0},
 \qquad \ell_g=\operatorname{lcm}\{1,2,\ldots,4g+2\}.
\]
In arbitrary dimension, Han--Jiao--Li--Liu
\cite[Theorem~1.2]{HJLL26} proved the discreteness of the volumes of
algebraically integrable foliations with canonical singularities on
normal projective varieties when the rank and the volume of a general
leaf are fixed. In our case, the volume of a general leaf is $2g-2$.
The difficulty is to find a positive lower bound independent of $g$.

On the other hand, the volume of $\mathcal F$ can be computed in terms
of the modular invariants of $f$. Let $\lambda(f)$ and $\delta(f)$
be the degrees of the pullbacks of the Hodge class and the total
boundary class by the moduli map of $f$, respectively. Put
$\kappa(f)=12\lambda(f)-\delta(f)$, cf.~\cite{Tan10} and
Section~\ref{sec:preliminaries}. By L\"u--Tan
\cite[Theorems~1.2 and~1.5]{LT24}, we have
\begin{equation}\label{eq:intro-slope}
 \frac{4(g-1)}{g}\lambda(f)\le
 \operatorname{vol}(\mathcal F)=\kappa(f)\le12\lambda(f).
\end{equation}
Here the first inequality follows from the slope inequality of
Cornalba--Harris \cite[Proposition~(4.3)]{CH88} and Xiao \cite{Xia87}
by passing to a semistable model, and the last one follows from
$\delta(f)\ge0$. Thus a uniform positive lower bound on
$\operatorname{vol}(\mathcal F)$ is equivalent to one on $\lambda(f)$.
In this connection, Liu--Tan \cite[Question~1.8]{LT22} asked whether
the sharp lower bound on $\lambda(f)$ for non-isotrivial fibrations
of genus $g$ has a positive lower limit as $g$ tends to infinity.

When $g=2$, Liu--Tan \cite[Theorems~1.1 and~1.2]{LT22} proved
the sharp lower bound $\kappa(f)\ge1/15$. For $g\ge3$ and
$\delta(f)>0$, they proved in \cite[Theorems~1.4 and~1.7]{LT22} that
\[
 \kappa(f)\ge
 \begin{cases}
 \dfrac{8}{315},&g=3,\\[5pt]
 \dfrac{g-1}{4g^2(2g+1)},&g\ge4.
 \end{cases}
\]
For non-isotrivial hyperelliptic fibrations of genus $g\ge4$,
X.-L.~Liu had already proved in his doctoral thesis
\cite[Theorem~6.10]{Liu12} that
\[
 \kappa(f)\ge\frac{g-1}{2(4g^2-1)}.
\]
This lower bound still tends to zero as $g$ tends to infinity.

Since every smooth curve of genus two is hyperelliptic, it is natural
to ask whether $1/15$ is still a lower bound for $\kappa(f)$ if
$f$ is a non-isotrivial hyperelliptic fibration of arbitrary genus.
Our main result gives an affirmative answer to this question.

\begin{theorem}\label{thm:main}
Let $f\colon S\to B$ be a non-isotrivial hyperelliptic fibration of
genus $g\ge2$ and $\mathcal F$ the foliation induced by $f$. Then
\[
 \operatorname{vol}(\mathcal F)=\kappa(f)\ge\frac1{15}.
\]
Moreover, the inequality is strict if $g\ge3$.
\end{theorem}

The lower bound in Theorem~\ref{thm:main} is sharp. In fact, it
is attained by the fibrations $f_{\kappa,n}$ of genus two constructed
by Liu--Tan \cite[Theorem~1.2]{LT22}. Since the inequality is strict
for $g\ge3$, the equality case is completely described in
\cite[Theorem~1.1(2)]{LT22}. We remark that $p_g(\mathcal F)=0$ in
this case by \cite[Theorem~1.1]{GHL26}.

Denote by $\kappa_{\rm hyp}(g)$ and $\lambda_{\rm hyp}(g)$ the infima
of $\kappa(f)$ and $\lambda(f)$, respectively, for non-isotrivial
hyperelliptic fibrations of genus $g$. By \eqref{eq:intro-slope} and
Theorem~\ref{thm:main}, we have $\lambda_{\rm hyp}(g)\ge1/180$ for
any $g\ge2$. This answers Liu--Tan's question
\cite[Question~1.8]{LT22} affirmatively in the hyperelliptic case.
Independently, Jiayao Wang obtained a similar result.

\smallskip
\noindent\textbf{Outline of the proof.}
By Liu--Tan, we may assume $g\ge3$. After a finite Galois base change
$\pi\colon C\to B$ of degree $d$, let $Y'$ be the minimal resolution
of the stable family of rational curves marked by the $2g+2$ branch
points and $R'$ the sum of the marked sections.

Olver's signature curve \cite{Olv99} determines the branch configuration
up to projective equivalence. Thus non-isotriviality implies that the
signature map $\sigma\colon Y'\dashrightarrow\mathbb P^1\times\mathbb P^1$
is dominant. By Galois invariance, $d\mid\deg\sigma$. An intersection
calculation gives
\[
 \kappa(f)\ge\frac{g-1}{12(2g-1)}\,\frac{\deg\sigma}{d}
 \ge\frac{g-1}{12(2g-1)}.
\]
Suppose that $\kappa(f)\le1/15$. If the branch points formed more
than one Galois orbit, a nonzero invariant logarithmic differential
would give $\kappa(f)\ge(g-1)/(6(2g-1))$. This would force $g=3$ and
$\kappa(f)=1/15$, a possibility excluded by studying the stabilizer of a node.

Thus the Galois action is transitive. Put the $i$-th branch point
at infinity and translate the others to have sum zero.
The coefficients of their monic polynomial are sections of powers
of the cotangent line bundle $L_i$ at the marking. Since the
configuration varies, suitable powers of two coefficients yield
sections of $L_i^w$ with nonconstant quotient. Expanding $\sigma$
and its Jacobian at the branch points allows us to take $w\le15$.
Since the stabilizer of the marking fixes this quotient, comparing
degrees gives
\[
 -\frac{(R')^2}{d}\ge\frac1w\ge\frac1{15}.
\]
We compare the contributions of the nodes to $\kappa(f)$ and
$-(R')^2/d$. Together with the restrictions on the node stabilizers,
this forces a tail with at most five markings. Specializing the
coefficients to a tail with the fewest markings then leads to a
contradiction.

The paper is organized as follows. In Section~\ref{sec:preliminaries},
we recall some basic facts about foliated surfaces and modular
invariants and describe the stable marked model. In
Section~\ref{sec:balanced}, we construct a balanced model and compute
the relevant intersection numbers. In Section~\ref{sec:signature}, we
prove that Olver's signature map is dominant and estimate its degree.
In Section~\ref{sec:roots}, we study the map and its Jacobian at the
branch points. Finally, we prove Theorem~\ref{thm:main} in
Section~\ref{sec:proof}.

\smallskip
\noindent\textbf{AI Declaration.}
The idea of using Olver's signature curve arose from discussions
with AI. We also used AI in developing the arguments concerning
the Jacobian and the degeneration of the branch divisor, in checking
the calculations and in improving the exposition. We take full
responsibility for the content of this paper.

\section{Preliminaries}\label{sec:preliminaries}

Let $f\colon S\to B$ be a fibration of genus $g\ge2$ and $\mathcal F$
the foliation induced by $f$. In this section we first recall the equality
\[
 \operatorname{vol}(\mathcal F)=\kappa(f).
\]
When $f$ is hyperelliptic, we express this volume in terms of the
branch divisor of the hyperelliptic covering.

\subsection{Foliations}

\begin{definition}
A \emph{foliation} $\mathcal F$ on $S$ is a saturated invertible
subsheaf $T_{\mathcal F}$ of $T_S$. We call $T_{\mathcal F}$ the
tangent bundle of $\mathcal F$ and denote by $K_{\mathcal F}$ a
canonical divisor of $\mathcal F$, i.e.,
$\mathcal O_S(K_{\mathcal F})\simeq T_{\mathcal F}^{\vee}$.
\end{definition}

A local generator $v$ of $\mathcal F$ is a holomorphic vector field
whose isolated zeros are the singularities of $\mathcal F$. At such
a zero $p$, let $\lambda_1,\lambda_2$ be the eigenvalues of the linear
part of $v$. They are determined up to a common nonzero factor since
local generators differ by a unit.

\begin{definition}
A singularity $p$ of $\mathcal F$ is said to be \emph{reduced} if,
after reordering the eigenvalues, $\lambda_2\ne0$ and
$\lambda_1/\lambda_2\notin\mathbb Q_{>0}$. The foliation $\mathcal F$
is \emph{reduced} if all its singularities are reduced.
\end{definition}

By Seidenberg's theorem~\cite{Sei68}, after a finite number of blow-ups
we obtain a reduced model $(X,\mathcal G)$ of $(S,\mathcal F)$.
The plurigenera $\dim H^0(X,mK_{\mathcal G})$ are independent of
the reduced model \cite[p.~14]{LT24}. Thus the geometric genus and
volume defined in the Introduction are birational invariants.

For an algebraically integrable foliation, resolving a rational first
integral $S\dashrightarrow\mathbb P^1$ and taking the Stein factorization
gives a fibration whose general fibers are the closures of the general
leaves. After further blow-ups we may assume the foliation is reduced.
Its canonical divisor restricts to the canonical divisor of a general
fiber. If the former is big, it has positive degree on a general fiber,
so the fiber has genus at least two. Conversely, $f$ induces the
foliation defined by the saturation of $\ker(df\colon T_S\to f^*T_B)$.

\subsection{Modular invariants}
The moduli map of the smooth fibers of $f$ extends uniquely to a
morphism $\mu_f\colon B\to\overline M_g$, since $B$ is smooth and
$\overline M_g$ is proper. For a rational divisor class $\gamma$ on
$\overline M_g$, put $\gamma(f)=\deg\mu_f^*\gamma$. We use the Hodge
class $\lambda$, the total boundary class $\delta$ and
$\kappa=12\lambda-\delta$, with the normalization given by semistable
reduction \cite{Tan10}.

\begin{proposition}\label{prop:modular}
Let $\mathcal F$ be the foliation induced by $f$. For a degree-$d$ cover
$\pi\colon C\to B$ of smooth projective curves, let $f_C\colon S_C\to C$
be the relatively minimal model of the base change, with $S_C$ smooth.
Then
\[
 \operatorname{vol}(\mathcal F)=\kappa(f),\qquad
 \kappa(f_C)=d\,\kappa(f),\qquad \delta(f_C)=d\,\delta(f).
\]
If $f_C$ is semistable, then $\kappa(f_C)=K_{S_C/C}^2$ and
$\delta(f_C)$ is the total number of nodes of its fibers.
\end{proposition}

\begin{proof}
The volume formula is due to L\"u--Tan
\cite[Theorem~1.2(iii)--(iv)]{LT24}. The base change formulas follow
from $\mu_{f_C}=\mu_f\circ\pi$. In the semistable case the modular
invariants $\kappa(f_C)$ and $\delta(f_C)$ are the self-intersection
of $K_{S_C/C}=K_{S_C}-f_C^*K_C$ and the relative topological Euler
number, respectively \cite[\S4.1]{LT24}. Each node contributes one
to the latter.
\end{proof}

If $f$ is isotrivial, then $\mu_f$ is constant and
$\operatorname{vol}(\mathcal F)=\kappa(f)=0$. Hence a fibration inducing
a foliation of general type is necessarily non-isotrivial.

\subsection{The stable marked model}
From now on, we assume that $f$ is hyperelliptic. We mark the
$2g+2$ ramification points of the hyperelliptic covering on the
geometric generic fiber of $f$.

\begin{definition}\label{def:stable}
Let $\pi\colon C\to B$ be a finite cover of smooth projective curves.
A \emph{stable marked model} of $f$ over $C$ is a family $f'\colon X\to C$ with
generic fiber $S\times_B\operatorname{Spec} \mathbb C(C)$ and sections
$V_1,\ldots,V_{2g+2}$ satisfying the following conditions.
\begin{enumerate}
\renewcommand{\labelenumi}{(\roman{enumi})}
\item The family $f'$ is semistable, that is, flat and projective with
connected, reduced geometric fibers having only nodes as singularities.
\item The ramification points extend to pairwise disjoint sections $V_j$
through the smooth locus of $f'$.
\item On the normalization of each rational component of a fiber there
are at least three special points, i.e., markings or preimages of nodes.
\end{enumerate}
\end{definition}

Write $(X;V_1,\ldots,V_{2g+2})$ for such a model. The hyperelliptic
involution $\iota$ extends uniquely to $X$ \cite[Remark~4.13]{GP21}.
Let $h\colon X\to Y=X/\langle\iota\rangle$ be the quotient map. Denote
the marked quotient by $(Y;R_1,\ldots,R_{2g+2})$, where $R_j=h(V_j)$.
Put $R=\sum_{j=1}^{2g+2}R_j$.

\begin{proposition}\label{prop:stable}
After a finite base change $\pi\colon C\to B$, there exists a stable
marked model $f'\colon X\to C$ of $f$. The quotient
$(Y;R_1,\ldots,R_{2g+2})$ is a stable marked curve of genus zero
over $C$. For any $c\in C$, the nodes of $X_c$ are exactly the
points lying over the nodes of $Y_c$. Away from the nodes, $h$ is
a double cover branched along $R$. Both $X$ and $Y$ have at worst
rational double points of type $A$.
\end{proposition}

\begin{proof}
After a finite base change all ramification points are rational over
the function field of the base. Liu's stable reduction theorem for
marked curves \cite[Corollary~2.20 and Remark~2.21]{Liu06} gives the
stable marked model after a further finite base change.

To see the remaining assertions, we work over the local ring of an
arbitrary point $c\in C$. By \cite[Lemmas~4.5, 4.7 and Proposition~4.12]{GP21},
after a possible finite extension one obtains the stable marked model
as a double cover of a stable marked curve of genus zero with the
branch locus and the nodes as stated above. By uniqueness this is the pullback
of $X$, with quotient as in \cite[Remark~4.13]{GP21}. Since formation
of the quotient commutes with flat base change, the assertions about
the geometric fibers and the branch locus descend.
Finally, at a node of either fiber the completed local equation is
$xy=t^a$, where $t$ is a local parameter at $c$ and $a\ge1$
\cite[\S2]{GP21}. Hence the surface is smooth at this point if $a=1$
and has a rational double point of type $A_{a-1}$ otherwise.
\end{proof}

Replacing $\pi$ by its Galois closure, we may assume that
$\pi\colon C\to B$ is Galois, since the stable marked model commutes
with base change \cite[Remark~2.21]{Liu06}. Put
\[
 d=\deg\pi=|\operatorname{Gal}(C/B)|.
\]
The natural semilinear action of $\operatorname{Gal}(C/B)$ on the
generic fiber permutes the ramification points. By uniqueness of the
stable marked model it extends to an action on $X$ over the given
action on $C$. It commutes with the
hyperelliptic involution and hence induces an action on $Y$.

Let $\rho\colon Y'\to Y$ be the minimal resolution of the quotient
surface $Y$. The action of $\operatorname{Gal}(C/B)$ lifts to $Y'$
by uniqueness. The minimal resolution of $xy=t^a$ inserts a chain of
$a-1$ smooth rational $(-2)$-curves, each of multiplicity one in
$t=0$. Thus the fibers of $Y'\to C$ are reduced trees of smooth
rational curves. Denote by $R_i'$ the strict transform of $R_i$ and
put $R'=\sum_i R_i'$.

\begin{proposition}\label{prop:quotient}
With the above notation, we have
\begin{equation}\label{eq:volume}
  d\,\kappa(f)=K_{X/C}^2=2\left(K_{Y'/C}+\frac12 R'\right)^2.
\end{equation}
\end{proposition}

\begin{proof}
Resolving the indeterminacy of $\rho^{-1}\circ h\colon X\dashrightarrow Y'$
gives a commutative diagram
\[
\begin{tikzcd}[column sep=large]
  \widetilde X \arrow[rr,"\widetilde h"] \arrow[d,"\mu"']
    && Y' \arrow[d,"\rho"] \\
  X \arrow[rr,"h"] \arrow[dr,"f'"'] && Y \arrow[dl] \\
  & C &
\end{tikzcd}
\]
where $\mu$ is birational and $\widetilde h$ is generically finite of
degree two. In codimension one the branch divisor of $h$ is $R$,
which is disjoint from the nodes. The ramification formula and the
crepancy of the minimal resolution of rational double points give
\[
  K_{X/C}=h^*\left(K_{Y/C}+\frac12 R\right),\qquad
  K_{Y'/C}+\frac12 R'=\rho^*\left(K_{Y/C}+\frac12 R\right).
\]
Thus $\mu^*K_{X/C}=\widetilde h^*(K_{Y'/C}+\frac12 R')$. Taking
self-intersections gives $K_{X/C}^2=2(K_{Y'/C}+\frac12 R')^2$.

Let $\nu\colon X'\to X$ be the minimal resolution. The same local
description of the resolution of $xy=t^a$ shows that the fibers of
$X'\to C$ remain reduced and nodal. To prove relative minimality,
let $E$ be a component of a fiber of $Y\to C$ containing $s$ nodes
and $r$ markings. The dualizing sheaf of the fiber restricts to
$\omega_E$ twisted by the $s$ nodes, so
\[
 (K_{Y/C}+\tfrac12 R)\cdot E=s-2+\tfrac r2\ge0.
\]
Indeed, if $s=0$, the intersection number is $g-1$. If $s\ge1$,
the inequality follows from $s+r\ge3$. Thus $K_{X'/C}=\nu^*K_{X/C}$
is nef on fibers. By adjunction, there is no vertical $(-1)$-curve.
Proposition~\ref{prop:modular} now gives $K_{X/C}^2=K_{X'/C}^2=d\,\kappa(f)$.
\end{proof}

\section{The balanced model}\label{sec:balanced}

To compute $\kappa(f)$ via Proposition~\ref{prop:quotient}, we contract
$Y'$ to a ruled surface while controlling the intersections of the
branch sections.

\begin{definition}
A \emph{balanced model} of $(Y,R)$ is a contraction of $Y'$ over $C$
onto a geometrically ruled surface $P$ such that at most $g+1$ of the
images of $R_1',\ldots,R_{2g+2}'$ pass through any point of $P$.
Write the contraction as
\[
  Y'=P_\ell \xrightarrow{\alpha_\ell} P_{\ell-1} \longrightarrow
  \cdots \longrightarrow P_1 \xrightarrow{\alpha_1} P_0=P,
\]
where $\alpha_i$ is the blow-up of $Q_i\in P_{i-1}$ with exceptional curve $E_i$.
Denote the images of the sections on $P_i$ by $R_j^{(i)}$ and put
\[
  R^{(i)}=\sum_{j=1}^{2g+2}R_j^{(i)},\qquad
  R^{(\ell)}=R',\qquad p_i=\operatorname{mult}_{Q_i}R^{(i-1)}.
\]
\end{definition}

\begin{proposition}\label{prop:balanced}
Every marked stable quotient of a hyperelliptic fibration admits a balanced
model with $2\le p_i\le g+1$ for every $i$.
\end{proposition}

\begin{proof}
We call a component of a reducible fiber a \emph{tail} if it meets
the other components in only one point. The dual graph of a fiber of
$Y'$ is obtained from that of the corresponding fiber of $Y$ by
subdividing some of its edges. By stability, each tail contains at
least two marked points. On the other hand, a reducible fiber has at
least two tails. Hence there exists a tail $E$ containing $p$ marked
points with $2\le p\le g+1$.

Since the fiber is reduced, $E^2=-1$. Contracting $E$, we obtain
again a reduced tree of smooth rational curves. Precisely the $p$
sections meeting $E$ pass through the image of $E$, which is a
smooth point of the new fiber. Count sections separately even when
they meet. Any new tail is the component formerly adjacent to $E$
and inherits its $p\ge2$ markings. We can therefore repeat the
contraction until all fibers are smooth. At each step the only new
coincidence occurs at the image of the contracted tail and involves
at most $g+1$ sections. The resulting surface is geometrically ruled
since it has a section. This gives a balanced model with
$2\le p_i\le g+1$ for every $i$.
\end{proof}

\begin{proposition}\label{prop:intersections}
On a balanced model as above, we have
\begin{align}
  d\,\kappa(f)
  &=\sum_{i=1}^\ell\left(\frac{3p_i(2g+2-p_i)}{4g+2}-2\right),
    \label{eq:balanced-kappa}\\
  (K_{Y'/C}+R')^2
  &=\sum_{i=1}^\ell\left(\frac{p_i(2g+2-p_i)}{2g+1}-1\right).
    \label{eq:balanced-log}
\end{align}
\end{proposition}

\begin{proof}
On $P$, both $K_{P/C}+2R_j^{(0)}$ and $R_j^{(0)}-R_k^{(0)}$ are
numerically equivalent to multiples of a fiber. Squaring the first
and using adjunction gives $K_{P/C}^2=0$. Squaring the second and
summing over $j<k$ gives
\[
  2\sum_{j<k}R_j^{(0)}\cdot R_k^{(0)}
  =(2g+1)\sum_j (R_j^{(0)})^2
  =\frac{2g+1}{2g+2}(R^{(0)})^2.
\]
Each blow-up decreases the total pairwise intersection number by
$\binom{p_i}{2}$, as each section through $Q_i$ has multiplicity one. Since the $R_j'$
are disjoint on $Y'$, it follows that
$2\sum_{j<k}R_j^{(0)}\cdot R_k^{(0)}=\sum_i p_i(p_i-1)$.
Combining these equalities and using the adjunction formula, we obtain
\[
  (R^{(0)})^2=\frac{2g+2}{2g+1}\sum_i p_i(p_i-1),\qquad
  K_{P/C}\cdot R^{(0)}=-\frac{(R^{(0)})^2}{2g+2}.
\]
For any rational number $s$, we have
\[
  K_{P_i/C}+sR^{(i)}
  =\alpha_i^*(K_{P_{i-1}/C}+sR^{(i-1)})+(1-sp_i)E_i.
\]
Squaring and summing over the blow-ups, we obtain
\begin{align*}
  (K_{Y'/C}+sR')^2
  &=\left(s^2-\frac{s}{g+1}\right)(R^{(0)})^2-\sum_i(1-sp_i)^2\\
  &=\sum_i\left(\frac{s(2-s)p_i(2g+2-p_i)}{2g+1}-1\right).
\end{align*}
Setting $s=\tfrac12$ and doubling the result, we obtain
\eqref{eq:balanced-kappa} by \eqref{eq:volume}. Setting $s=1$ gives
\eqref{eq:balanced-log}.
\end{proof}

From now on, we assume that $f$ is non-isotrivial.

\begin{corollary}\label{cor:bound}
One has $\ell\ge1$, $\delta(f)>0$ and
\begin{equation}\label{eq:bound}
  (K_{Y'/C}+R')^2=\frac{2d\,\kappa(f)+\ell}{3}
  \le\frac{2g-1}{2g-2}\,d\,\kappa(f).
\end{equation}
\end{corollary}

\begin{proof}
If $\ell=0$, three disjoint sections trivialize $Y'$ over $C$. Every other
section then defines a map $C\to\mathbb P^1\setminus\{0,1,\infty\}$, which
is constant since $C$ is complete. Thus the branch configuration is constant,
contradicting non-isotriviality. Hence $\ell\ge1$ and $Y$ has a nodal fiber.
By Proposition~\ref{prop:stable} the corresponding fiber of $X$ is
nodal and remains singular after resolution. Thus
$d\,\delta(f)>0$ by Proposition~\ref{prop:modular}.

Proposition~\ref{prop:intersections} gives the equality in \eqref{eq:bound}.
For $2\le p_i\le g+1$, each summand in \eqref{eq:balanced-kappa} is
at least $\frac{2g-2}{2g+1}$, its value at $p_i=2$. Substituting
$\ell\le\frac{2g+1}{2g-2}\,d\,\kappa(f)$ into the equality gives
the desired upper bound.
\end{proof}

Put $D=K_{Y'/C}+R'$. Since the sections are disjoint, adjunction gives
$D\cdot R'=0$. As $Y'$ is obtained from $P$ by $\ell$ blow-ups, we have
$D^2+(R')^2=K_{Y'/C}^2=K_{P/C}^2-\ell=-\ell$. Thus
\eqref{eq:balanced-log} gives
\begin{equation}\label{eq:psi}
 -(R')^2=D^2+\ell
 =\sum_{i=1}^{\ell}\frac{p_i(2g+2-p_i)}{2g+1}.
\end{equation}

\section{Olver's signature map}\label{sec:signature}

To bound $D^2/d$ from below, we apply Olver's construction to the
binary form $F(X,Y)$ of degree $2g+2$ defining the branch divisor
on a smooth fiber of $Y'\to C$. We write $F$ also for $F(x,1)$
and use primes for derivatives with respect to $x$.

\begin{definition}\label{def:covariants}
Following Olver \cite[(5.12), (5.14) and (5.15)]{Olv99}, we define
the covariants $H,T,U$ of $F$ by
\begin{equation}\label{eq:covariants}
\begin{aligned}
 H&=FF''-\frac{2g+1}{2g+2}(F')^2,\\
 T&=FH'-\frac{2g}{g+1}F'H,\\
 U&=FT'-\frac{3g}{g+1}F'T.
\end{aligned}
\end{equation}
We use the same letters for their homogenizations of degrees
$4g,6g,8g$, respectively.
\end{definition}

\begin{proposition}\label{prop:covariants}
The covariants $H,T,U$ give rise to nonzero global sections of
\[
 \mathcal O_{Y'}(2D),\qquad \mathcal O_{Y'}(3D),\qquad
 \mathcal O_{Y'}(4D),
\]
respectively. The same holds on a balanced model $P$ with
$K_{P/C}+R^{(0)}$ in place of $D$. Moreover, $D$ is nef.
\end{proposition}

\begin{proof}
We first consider the balanced model $P$. Locally over $C$, choose
a fiber coordinate $x$ and write $F(x)=0$ for the equation of
$R^{(0)}$ in this affine chart. Then $dx/F$ is a local generator
of $\omega_{P/C}(R^{(0)})$. Under a change of coordinates, we have
\[
 x=\frac{\alpha y+\beta}{\gamma y+\delta},\qquad
 \widehat F(y)=\varepsilon(\gamma y+\delta)^{2g+2} F(x),\qquad
 \Delta=\alpha\delta-\beta\gamma,
\]
where $\varepsilon$ and $\Delta$ are units on the base. Put
$\theta=\varepsilon\Delta(\gamma y+\delta)^{2g}$. Relative
differentiation gives
\begin{equation}\label{eq:change}
 \frac{dx}{F}=\theta\frac{dy}{\widehat F},\quad
 H(\widehat F)=\theta^2H(F),\quad T(\widehat F)=\theta^3T(F),\quad
 U(\widehat F)=\theta^4U(F).
\end{equation}
Indeed, the first two identities follow by substitution. For the
last two, use $\widehat F\,dx/dy=\theta F$ and
\[
 \frac{d\widehat F}{dy}=\theta F'+
 \frac{g+1}{g}\,\widehat F\,\frac{1}{\theta}\frac{d\theta}{dy}.
\]
The terms involving $d\theta/dy$ cancel in each recurrence in
\eqref{eq:covariants}. In particular, the change $x=1/y$ gives the
claimed degree bounds for homogenization.
Thus the local sections $H(F)(dx/F)^2$ glue to a global section of
$\mathcal O_P(2(K_{P/C}+R^{(0)}))$. The same argument applies to $T$
and $U$. By \eqref{eq:covariants}, none of these sections vanishes at
a simple root of $F$.

For each fiber component $E$ of $Y'$, contract the other components of
that fiber one tail at a time. Locally over $C$, this gives a
$\mathbb P^1$-bundle isomorphic to $Y'$ near the generic point of $E$.
By \eqref{eq:change} over $\mathbb C(C)$, the resulting sections agree on the
generic fiber with those constructed above. Hence they are regular at
the generic point of $E$. They are therefore regular in codimension one
and extend to $Y'$ by normality.

It remains to prove the nefness of $D$. For a fiber component
$E$ containing $s$ nodes and $r$ markings, we have
$D\cdot E=s+r-2\ge0$ by stability, with equality on the unmarked
components inserted by the resolution. Also, $D\cdot R_i'=0$ by
adjunction.
Suppose that $D\cdot A<0$ for some other irreducible horizontal
curve $A$. Then $A$ is a component of the zero divisor of $H$ and
$A^2<0$, since this divisor is linearly equivalent to $2D$. Adjunction
and the Hurwitz formula for the normalization of $A$ over $C$ now give
\[
 0>D\cdot A\ge K_{Y'/C}\cdot A\ge -A^2>0.\qedhere
\]
\end{proof}

\begin{definition}\label{def:signature}
With the normalization in Definition~\ref{def:covariants}, the
\emph{signature map} of $F$ in the sense of Olver
\cite[Definition~8.59]{Olv99} is
\[
 \sigma_F\colon\mathbb P^1\dashrightarrow\mathbb P^1\times\mathbb P^1,
 \qquad x\longmapsto
 \left(\frac{T^2}{H^3},\frac{U}{H^2}\right).
\]
We denote by $\Sigma_F=\overline{\operatorname{im}\sigma_F}$ the
\emph{signature curve} of $F$.
\end{definition}

Since $F$ is square-free, $H$ is nonzero at every root of $F$.
If $H$ vanishes to order $m>0$ at a point of $\mathbb P^1$, then
$T=FH'-\frac{2g}{g+1}F'H$ has order $m-1$ there. Thus $T^2/H^3$ has
a pole of order $m+2$. As a section of $\mathcal O_{\mathbb P^1}(4g)$,
$H$ has a zero, so $T^2/H^3$ is nonconstant, cf.~\cite[Theorem~11]{Olv15}.
Moreover, $\sigma_F$
extends to a morphism on $\mathbb P^1$, and its image in the affine
chart $\mathbb A^2$ comes precisely from $H\ne0$. Hence
$\Sigma_F\cap\mathbb A^2$ is Olver's signature set up to a fixed
rescaling of the two coordinates.

\begin{proposition}\label{prop:dominance}
The fiberwise signatures induce a dominant rational map
\[
 \sigma\colon Y'\dashrightarrow\mathbb P^1\times\mathbb P^1.
\]
\end{proposition}

\begin{proof}
By \eqref{eq:change}, the pair $(T^2/H^3,U/H^2)$ defines a rational
map $\sigma$ on $Y'$. Since $Y'$ is irreducible, so is
$Z=\overline{\operatorname{im}\sigma}$. For general $t\in C$, we have
$\sigma|_{Y'_t}=\sigma_{F_t}$, where $F_t$ cuts out the branch divisor
on $Y'_t\simeq\mathbb P^1$. By the preceding observation,
$\Sigma_{F_t}$ is an irreducible curve in $Z$.

For general $t,u\in C$ both Hessians are nonzero. Olver's equivalence
theorem \cite[Theorem~8.61]{Olv99} and the branch criterion for
hyperelliptic curves \cite[\S2E1]{LRS13} therefore give
\[
 \Sigma_{F_t}=\Sigma_{F_u}
 \quad\Longleftrightarrow\quad
 \bigl(Y'_t,R'|_{Y'_t}\bigr)\simeq\bigl(Y'_u,R'|_{Y'_u}\bigr)
 \quad\Longleftrightarrow\quad
 X_t\simeq X_u.
\]
If $\sigma$ were not dominant, then $1=\dim\Sigma_{F_t}\le\dim Z<2$,
whence $\Sigma_{F_t}=Z$ for general $t$. Thus $X\to C$, and hence
the original fibration, would be isotrivial, a contradiction.
\end{proof}

\begin{proposition}\label{prop:degree}
The signature map $\sigma$ is invariant under $\operatorname{Gal}(C/B)$.
Moreover,
\[
 d\mid\deg\sigma,\qquad \deg\sigma\le24D^2.
\]
\end{proposition}

\begin{proof}
The rational functions defining $\sigma$ are $T^2/H^3$ and $U/H^2$.
By Proposition~\ref{prop:covariants},
\begin{equation}\label{eq:signature-sections}
 T^2,H^3\in H^0(Y',\mathcal O_{Y'}(6D)),\qquad
 U,H^2\in H^0(Y',\mathcal O_{Y'}(4D)).
\end{equation}
Fix $\tau\in\operatorname{Gal}(C/B)$. Since $\tau$ permutes the sections
$R_i'$, its restriction $\tau_t$ to a general fiber pulls $F_{\tau(t)}$
back to a scalar multiple of $F_t$. By \eqref{eq:change}, $T^2$ and $H^3$
both scale by $\theta^6$, and $U$ and $H^2$ by $\theta^4$. Thus the left diagram
commutes for general $t$, giving $\sigma\circ\tau=\sigma$ by density.
\[
\begin{tikzcd}[column sep={5.6em,between origins},
               row sep={3.7em,between origins}, labels={font=\small}]
  Y'_t \arrow[rr,"\tau_t","\sim"'] \arrow[dr,dashed,"\sigma_{F_t}"']
    && Y'_{\tau(t)} \arrow[dl,dashed,"\sigma_{F_{\tau(t)}}"]
    &[2em] \widetilde Y \arrow[d,"\beta"'] \arrow[drr,"\widetilde\sigma"] && \\
  & \mathbb P^1\times\mathbb P^1 && Y' \arrow[rr,dashed,"\sigma"']
    && \mathbb P^1\times\mathbb P^1
\end{tikzcd}
\]
In the right diagram, $\beta$ resolves the indeterminacy of $\sigma$.
A general fiber of $\widetilde\sigma$ misses the exceptional locus
and the fibers over ramification points of $\pi$, since their images
have dimension at most one. It thus identifies with $\deg\sigma$
distinct points of $Y'$ forming free $\operatorname{Gal}(C/B)$-orbits
of size $d$. Hence $d\mid\deg\sigma$.

Put
$A_1=\widetilde\sigma^*\mathcal O(1,0)$ and
$A_2=\widetilde\sigma^*\mathcal O(0,1)$. The two pairs of sections
in \eqref{eq:signature-sections} span pencils whose pullbacks have fixed
parts linearly equivalent to $6\beta^*D-A_1$ and $4\beta^*D-A_2$,
respectively. Since $A_1,A_2$ and $\beta^*D$ are nef,
\[
 \deg\sigma=\deg\widetilde\sigma=A_1\cdot A_2
 \le 6\beta^*D\cdot A_2\le24(\beta^*D)^2=24D^2.\qedhere
\]
\end{proof}

\begin{remark}
Combining Proposition~\ref{prop:degree} with \eqref{eq:bound} gives
\[
 \kappa(f)\ge\frac{g-1}{12(2g-1)}\frac{\deg\sigma}{d}.
\]
In particular, if $g\ge3$ and $\kappa(f)<1/15$, then
$\deg\sigma<2d$. Hence $\deg\sigma=d$ by
Proposition~\ref{prop:degree}.
\end{remark}

\section{The signature map at the branch points}\label{sec:roots}

When the action of $\operatorname{Gal}(C/B)$ on the branch points is
not transitive, we can improve the bound in Section~\ref{sec:signature}.

\begin{lemma}\label{trans}
If $\operatorname{Gal}(C/B)$ does not act transitively on the $2g+2$ markings, then
\[
 \kappa(f)\ge\frac{g-1}{6(2g-1)}.
\]
\end{lemma}

\begin{proof}
By adjunction the residue of $A\in H^0(Y',\omega_{Y'/C}(R'))$
along $R_i'$ is a section of $\mathcal O_{R_i'}$, hence a constant
$\rho_i$ since $R_i'\simeq C$ is projective. On the generic fiber
the residues sum to zero and determine $A$ uniquely, since
$\mathbb P^1$ has no nonzero regular differentials. For
$\tau\in\operatorname{Gal}(C/B)$ we have
\[
 \operatorname{Res}_{R_i'}(\tau^*A)
 =\tau^*\bigl(\operatorname{Res}_{R_{\tau(i)}'}A\bigr)
 =\rho_{\tau(i)}.
\]
Thus $A$ is invariant if and only if the residues are constant on
each orbit. With one orbit, invariance would give
$(2g+2)\rho_1=0$, hence $A=0$.

Choose two distinct orbits of sizes $r$ and $s$. Set $\rho_i=s$ on
the first, $\rho_i=-r$ on the second and $\rho_i=0$ elsewhere.
In a coordinate $x$ on the generic fiber with all markings $x_i$
finite, put
\[
 A=\sum_{i=1}^{2g+2}\rho_i\frac{dx}{x-x_i}.
\]
Since $\sum_i\rho_i=rs-sr=0$, $A$ is regular at infinity.
As in Proposition~\ref{prop:covariants}, retain any fiber component
and contract the others. Choosing infinity away from the specialized
markings makes all $x_i$ regular near the given point of $C$, so $A$
is regular at the generic point of the retained component. Thus $A$
extends to a nonzero invariant section of $\mathcal O_{Y'}(D)$.

With $H,T,U$ as in Proposition~\ref{prop:covariants}, the rational functions
\[
 H/A^2,\qquad T/A^3,\qquad U/A^4
\]
are quotients of sections of $\mathcal O_{Y'}(2D)$, $\mathcal O_{Y'}(3D)$
and $\mathcal O_{Y'}(4D)$, respectively. Since $A$ is invariant and
the tensors defined by $H,T,U$ are invariant by \eqref{eq:change},
so are the three quotients. They generate a field containing both
coordinates of $\sigma$, hence of transcendence degree two by
Proposition~\ref{prop:dominance}. Choose two algebraically independent
quotients. As in Proposition~\ref{prop:degree}, the resulting map has
degree divisible by $d$ and at most $3\cdot4D^2=12D^2$.
Thus \eqref{eq:bound} gives
\[
 \kappa(f)\ge\frac{2(g-1)}{2g-1}\,\frac{D^2}{d}
 \ge\frac{g-1}{6(2g-1)}.\qedhere
\]
\end{proof}

For each $i$, let $s_i\colon C\to Y'$ be the section with image $R_i'$.
The cotangent line bundle on $C$ at the $i$-th marking is
\[
 L_i:=s_i^*\omega_{Y'/C}\simeq\omega_{Y'/C}|_{R_i'}
 \simeq\mathcal O_{R_i'}(-R_i'),
\]
where we identify $R_i'$ with $C$ via $s_i$ and use adjunction for the
last isomorphism. In particular, $\deg L_i=-(R_i')^2$. As the
sections are disjoint, we may write
\[
 \Psi:=\frac1d\sum_{i=1}^{2g+2}\deg L_i=-\frac{(R')^2}{d}.
\]
Since $p_j(2g+2-p_j)\ge4g$, comparing the summands in
\eqref{eq:balanced-kappa} and \eqref{eq:psi} gives
$\kappa(f)\ge\frac{g-1}{2g}\Psi$. We refine this comparison in
\eqref{budget}.

Assume for the rest of this section that $\operatorname{Gal}(C/B)$
acts transitively on the markings. Then the $R_i'$ have equal
self-intersection, so $\deg L_i=d\Psi/(2g+2)$. Fix $i$ and denote
its stabilizer by $\operatorname{Gal}(C/B)_i$. To bound $\Psi$ from
below, we seek a nonconstant quotient of sections of the same power
of $L_i$ that is invariant under this stabilizer.

Put the $i$-th branch point at infinity on the generic fiber.
Following Fedorchuk \cite[Lemma~2.9 and Example~3.7]{Fed14}, translate
the affine coordinate $y$ so that the other $2g+1$ branch points sum
to zero. Write their monic polynomial as
\begin{equation}\label{center}
 y^{2g+1}+c_2y^{2g-1}+c_3y^{2g-2}+\cdots+c_{2g+1}.
\end{equation}

\begin{lemma}\label{ratios}
The coefficients $c_k$ in \eqref{center} define global sections
$c_k\in H^0(C,L_i^k)$ with no common zero.
Let $P,Q\in\mathbb C[c_2,\ldots,c_{2g+1}]$ have the same weight $w$,
that is, $\sum_k k e_k=w$ for every monomial $\prod_k c_k^{e_k}$
in either polynomial. Suppose $Q\not\equiv0$ on $C$.
If $P/Q$ is nonconstant, it induces a map of degree at most $w\Psi$
from $C/\operatorname{Gal}(C/B)_i$ to $\mathbb P^1$, so $w\Psi\ge1$.
If $w\Psi<1$, then
$P=\lambda Q$ as sections, with the same $\lambda\in\mathbb C$
for every marking.
\end{lemma}

\begin{proof}
Fix $t\in C$ and contract all components of $Y'_t$ except the one
meeting $R_i'$, as in the proof of Proposition~\ref{prop:covariants}.
The resulting $\mathbb P^1$-bundle agrees with $Y'$ near the marking.
With $R_i'$ at infinity, the other markings have regular finite
coordinates near $t$. Subtracting their mean preserves regularity.
In this centered coordinate $y$, the coefficient $c_k$ is $(-1)^k$
times the $k$-th elementary symmetric function of these coordinates,
so it is regular near $t$.

Put $x=1/y$. Since $x$ is a fiber parameter at $R_i'$, its relative
differential $dx$ restricts to a local frame of $L_i$. On an overlap,
two choices of $y$ differ by an affine transformation. The translation
term vanishes because the finite coordinates sum to zero in both
charts. Thus $\widetilde y=\alpha y$, where $\alpha$ is a unit
since $x$ and $\widetilde x=x/\alpha$ are both parameters along the
marking. Taking relative differentials, we obtain
\[
 \widetilde c_k=\alpha^k c_k,\qquad
 d\widetilde x=\alpha^{-1}dx,\qquad
 \widetilde c_k(d\widetilde x)^{\otimes k}=c_k(dx)^{\otimes k}.
\]
The local tensors therefore glue to a global section of $L_i^k$,
which we also denote by $c_k$.

In the stable fiber the component carrying the $i$-th marking has at
least two other special points. Each attached subtree carries markings,
so the other markings specialize to at least two distinct points
after contraction. Thus \eqref{center} cannot specialize to
$y^{2g+1}$, and some $c_k(t)$ is nonzero.

By homogeneity, $P,Q\in H^0(C,L_i^w)$.
Each $\tau\in\operatorname{Gal}(C/B)$ carries the centered coordinate
at $i$ to that at $\tau(i)$ up to scaling. The factor $\alpha^w$
cancels in $P/Q$, so the stabilizer $\operatorname{Gal}(C/B)_i$ fixes
$P/Q$. If $P/Q=\lambda$ is constant, then $P=\lambda Q$ on all of
$C$ by regularity, with the same $\lambda$ at every marking by
transitivity.

Otherwise $P/Q$ belongs to the function field of the quotient,
\[
 \mathbb C\bigl(C/\operatorname{Gal}(C/B)_i\bigr)
 =\mathbb C(C)^{\operatorname{Gal}(C/B)_i}.
\]
It therefore defines a morphism $\varphi$ from this smooth projective
curve to $\mathbb P^1$. The quotient map has degree
$|\operatorname{Gal}(C/B)_i|=d/(2g+2)$ by orbit--stabilizer.
Removing the common zeros of $P$ and $Q$ on $C$ gives
\[
 1\le\deg\varphi
 =\frac{w\deg L_i-\sum_{t\in C}\min\{\operatorname{ord}_tP,\operatorname{ord}_tQ\}}
 {|\operatorname{Gal}(C/B)_i|}\le w\Psi.\qedhere
\]
\end{proof}

\begin{corollary}\label{cor:quotient}
On the generic fiber, let $u$ be the least $k\ge2$ with $c_k\ne0$
in \eqref{center}.
After a finite extension of $\mathbb C(C)$, rescale $y$ so that
$c_u=1$ and let $v$ be the first index for which $c_v$ is nonconstant.
Then $u,v$ are well defined and independent of the marking.
For $w=\operatorname{lcm}(u,v)$, the original coefficients satisfy
\begin{equation}\label{weight}
 \frac{c_v^{w/v}}{c_u^{w/u}}\in\mathbb C(C)\setminus\mathbb C,
 \qquad \Psi\ge\frac1w.
\end{equation}
\end{corollary}

\begin{proof}
Since \eqref{center} has distinct roots, some $c_k$ is nonzero.
Replacing $y$ by $c_u^{-1/u}y$ makes $c_u=1$. Some coefficient must
still vary, since otherwise the branch configuration would be constant,
contrary to non-isotriviality. Two choices of the root differ by a
$u$-th root of unity, so they give the same $v$. Transitivity gives
the same $u,v$ at every marking.

The least common weight of positive powers of $c_u$ and $c_v$ is $w$.
Thus the quotient in \eqref{weight} is unchanged by rescaling.
In the normalized coordinate it equals $c_v^{w/v}$, which is
nonconstant. Lemma~\ref{ratios} applied to the original coefficients
on $C$ gives the inequality.
\end{proof}

To turn \eqref{weight} into a uniform lower bound for $\Psi$, we
bound $u$ and $u+v$ by counting zeros on the generic fiber.

\begin{proposition}\label{jac}
The second coordinate $b=U/H^2$ of $\sigma$ takes the same value
$b_0$ at all branch points of the generic fiber. At each such point,
$b-b_0$ and the Jacobian of $\sigma$ vanish to order at least $u$
and $u+v-1$, respectively. Consequently,
\[
 u\le\frac{4g}{g+1}<4,\qquad u+v\le\frac{10g}{g+1}<10.
\]
In particular, $u\le3$, $u+v\le9$ and $\operatorname{lcm}(u,v)\le15$.
If $g\le8$, then $u+v\le8$.
\end{proposition}

\begin{proof}
Write $a=T^2/H^3$ for the first coordinate of $\sigma$.
Since $\sigma$ is dominant by Proposition~\ref{prop:dominance} and
we work in characteristic zero, $da\wedge db\ne0$. In a local
parameter $t$ on $C$ and a fiber coordinate $x$, write
\[
 da\wedge db=J\,dx\wedge dt,\qquad
 J=a'\partial_t b-b'\partial_t a.
\]
A change of fiber parameter multiplies $J$ by a unit, since the
term in $dt$ in the new differential disappears upon wedging with $dt$.

At the $i$-th branch point take $x=1/y$. Substituting $y=1/x$
in \eqref{center} and multiplying by $x^{2g+2}$ gives, up to a scalar,
\begin{equation}\label{local}
 F=x(1+c_2x^2+c_3x^3+\cdots+c_{2g+1}x^{2g+1}).
\end{equation}
Normalize $c_u=1$ as in Corollary~\ref{cor:quotient}. The auxiliary
base change is unramified over a general point of $C$, so it does
not change the orders along the markings. By the choice of $u$ and
$v$, both $F/x$ and $F'$ have no terms of degrees
$1,\ldots,u-1$, and all coefficients below degree $v$ are constant.
These two properties are preserved by sums, products, $x\,d/dx$ and
inversion of a series with nonzero constant term. Since
$F\,d/dx=(F/x)(x\,d/dx)$ and $H(0)\ne0$, \eqref{eq:covariants}
gives the same properties for $H,T,U$ and hence for $a,b$.

Since $F'(0)=1$ in \eqref{local}, the value $b_0=b(0)$ depends only
on $g$. Thus $b-b_0=O(x^u)$ at every branch point. On the generic
fiber the section
\[
 U-b_0H^2\in H^0(\mathbb P^1,\mathcal O(8g))
\]
is nonzero by the dominance of $\sigma$. It vanishes to order at
least $u$ at each of the $2g+2$ branch points. Thus
$(2g+2)u\le8g$, giving the first bound.

Differentiating with respect to $x$ and $t$, with the normalized
$x$ held fixed under $\partial_t$, gives
\[
 a',b'=O(x^{u-1}),\qquad
 \partial_t a,\partial_t b=O(x^v).
\]
It follows that $\operatorname{ord}_{x=0}J\ge u+v-1$.

Finally, return to a single fiber coordinate $x$ over $\mathbb C(C)$
in which all the branch points are finite. Differentiating
$a=T^2/H^3$ and $b=U/H^2$ gives
\[
 J=\frac{T}{H^6}
 \det\begin{pmatrix}
  2H&3T&4U\\ H'&T'&U'\\
  \partial_t H&\partial_t T&\partial_t U
 \end{pmatrix}.
\]
The determinant is nonzero and has degree at most
$4g+6g+8g-1=18g-1$ in $x$, since each term contains one
$x$-derivative. At every branch point $H$ and $T$ are nonzero,
so the determinant vanishes there to order at least $u+v-1$.
Hence $(2g+2)(u+v-1)\le18g-1$. Since the left side is even,
\[
 u+v\le 1+\frac{9g-1}{g+1}=\frac{10g}{g+1}.
\]
As $u,v$ are integers, $u\le3$ and $u+v\le9$. If $g\le8$, then
$10g/(g+1)<9$, so $u+v\le8$.
For $u=2$ we have $v\le7$, giving $\operatorname{lcm}(u,v)\le14$.
For $u=3$ we have $v\le6$, and the maximum is $15$ at $v=5$.
\end{proof}

\section{Proof of the main theorem}\label{sec:proof}

Assume $g\ge3$. We will show that $\kappa(f)\le1/15$ forces
transitivity on the markings. We then use the formulas for $\kappa(f)$
and $\Psi$ in Lemma~\ref{lem:node-orbit} together with \eqref{weight}
to find a tail with at most five markings. We derive a contradiction
by specializing \eqref{center} to this tail.

By Corollary~\ref{cor:bound}, $Y\to C$ has a singular fiber.
Among the tails of all singular fibers of $Y\to C$, choose one,
say $E$, carrying the fewest markings. Let $p$ be their number and
put $q=2g+2-p$. Each singular fiber has at least two tails and each
tail carries at least two markings, so $2\le p\le g+1$.

\subsection{Orbits of nodes}

For a node $Q\in Y_c$, let $a_Q$ be its \emph{thickness}, so that
$Y$ has completed local equation $xy=t^{a_Q}$ at $Q$, with $t$ a
local parameter at $c\in C$. Since the dual graph is a tree,
the partial normalization of $Y_c$ at $Q$ has two connected components.
Write $j_Q$ and $2g+2-j_Q$ for their numbers of markings, with
$j_Q\le g+1$. We call $j_Q$ the \emph{type} of $Q$.
Each side contains a tail, so $j_Q\ge p$. For $P\in Y$ or $P\in C$,
write $\operatorname{Gal}(C/B)_P=\{\gamma\in\operatorname{Gal}(C/B)
\mid\gamma(P)=P\}$ for its stabilizer.

\begin{lemma}\label{lem:node-orbit}
Let $\mathcal N$ consist of one representative from each
$\operatorname{Gal}(C/B)$-orbit in the set of nodes of all fibers
of $Y\to C$. Then
\begin{equation}\label{eq:orbit}
\begin{aligned}
 \kappa(f)&=\sum_{Q\in\mathcal N}
 \frac{a_Q}{|\operatorname{Gal}(C/B)_Q|}
 \left(\frac{3j_Q(2g+2-j_Q)}{4g+2}-2\right),\\
 \Psi&=\sum_{Q\in\mathcal N}
 \frac{a_Q}{|\operatorname{Gal}(C/B)_Q|}
 \frac{j_Q(2g+2-j_Q)}{2g+1}.
\end{aligned}
\end{equation}
\end{lemma}

\begin{proof}
The minimal resolution of $xy=t^{a_Q}$ inserts $a_Q-1$ unmarked
rational curves. In the dual graph of $Y'_c$ the edge corresponding
to $Q$ is thus replaced by a path of $a_Q$ edges, each separating
$j_Q$ markings from the other $2g+2-j_Q$.

Contracting a tail transfers its markings to the adjacent component
and hence preserves the partition of the markings determined by every
remaining edge. When an edge over $Q$ is removed, $p_i$ counts the
markings on the contracted side. Thus
\[
 p_i(2g+2-p_i)=j_Q(2g+2-j_Q).
\]

The contractions in Proposition~\ref{prop:balanced} remove each edge
exactly once. The $d/|\operatorname{Gal}(C/B)_Q|$ nodes in the orbit
of $Q$ have the same thickness and type. Hence this orbit gives
$a_Qd/|\operatorname{Gal}(C/B)_Q|$ equal summands in each of
\eqref{eq:balanced-kappa} and \eqref{eq:psi}.
Since $-(R')^2=d\Psi$, division by $d$ gives \eqref{eq:orbit}.
\end{proof}

Fix a node $Q\in Y_c$ and put $j=j_Q$. If
$\gamma\in\operatorname{Gal}(C/B)_Q$, then
$Q=\gamma(Q)\in\gamma(Y_c)=Y_{\gamma(c)}$. Since $Q\in Y_c$,
we have $\gamma(c)=c$. Hence
$\operatorname{Gal}(C/B)_Q\subseteq\operatorname{Gal}(C/B)_c$.

In local analytic coordinates at $c$ and $\pi(c)$, the map
$\pi\colon C\to B$ has the form $t\mapsto t^m$, where $m$ is the
ramification index at $c$. For $\gamma\in\operatorname{Gal}(C/B)_c$,
the equality $\pi\circ\gamma=\pi$ gives $\gamma(t)^m=t^m$. Thus
$\gamma(t)=\zeta t$ for some $m$-th root of unity $\zeta$. Since
an automorphism of $C$ is determined by its germ at $c$, this embeds
$\operatorname{Gal}(C/B)_c$ into the group of $m$-th roots of unity.
Hence both stabilizers are cyclic.

\begin{lemma}\label{lem:node-bound}
Let $E_1,E_2$ be the components of $Y_c$ through $Q$, with $E_1$ on
the side carrying $j$ markings. Let $\tau$ generate
$\operatorname{Gal}(C/B)_Q$. If $\tau$ preserves both branches, the orders
\[
 r:=\operatorname{ord}(\tau|_{E_1}),\qquad
 s:=\operatorname{ord}(\tau|_{E_2})
\]
satisfy
\begin{equation}\label{eq:order}
 r\le j,\qquad s\le 2g+2-j,\qquad
 \frac{a_Q\operatorname{lcm}(r,s)}{|\operatorname{Gal}(C/B)_Q|}
 \in\mathbb Z_{>0}.
\end{equation}
For every node $Q$ of type $j$, we have
$|\operatorname{Gal}(C/B)_Q|\le a_Qj(2g+2-j)$ and hence
\begin{equation}\label{arith}
 \frac{a_Q}{|\operatorname{Gal}(C/B)_Q|}
 \left(\frac{3j(2g+2-j)}{4g+2}-2\right)
 \ge
 \frac{3}{4g+2}-\frac{2}{j(2g+2-j)}.
\end{equation}
\end{lemma}

\begin{proof}
Write $\tau(t)=\zeta t$ with $\operatorname{ord}(\zeta)=|\operatorname{Gal}(C/B)_Q|$.
Suppose $\tau$ preserves both branches. If $r>1$, then $\tau|_{E_1}$
is conjugate to multiplication by a primitive $r$-th root of unity
on $\mathbb P^1$. It fixes $Q$ and one other point. By stability
there is a nonfixed special point, whose orbit has length $r$. Each
point in this orbit is a marking or leads to a distinct subtree
carrying a marking. Hence $r\le j$. This is immediate for $r=1$,
and similarly $s\le2g+2-j$.

In $xy=t^{a_Q}$ take $x$ and $y$ as parameters on $E_1$ and $E_2$,
respectively. Their divisors are $a_QE_2$ and $a_QE_1$. By normality,
$\tau(x)=\alpha x$ and $\tau(y)=\beta y$ for units $\alpha,\beta$.
Applying $\tau$ to the local equation gives
$\alpha(Q)\beta(Q)=\zeta^{a_Q}$. The two tangent multipliers have
orders dividing $r$ and $s$, so $\zeta^{a_Q\operatorname{lcm}(r,s)}=1$,
proving \eqref{eq:order}.

If $\tau$ interchanges the branches, then $j=g+1$ and
$\tau(x)=\alpha y$, $\tau(y)=\beta x$ for units $\alpha,\beta$.
By the same orbit count, $\tau^2|_{E_1}$ has order at most $j$.
Its multiplier at $Q$ is $\alpha(Q)\beta(Q)=\zeta^{a_Q}$, so
$|\operatorname{Gal}(C/B)_Q|\le a_Qj$.

Together with \eqref{eq:order} and $\operatorname{lcm}(r,s)\le rs$,
this gives $|\operatorname{Gal}(C/B)_Q|\le a_Qj(2g+2-j)$ in both cases.
Since $j(2g+2-j)\ge4g$, the factor in parentheses in \eqref{arith}
is positive, giving the desired inequality.
\end{proof}

\begin{proposition}\label{prop:small-volume}
Suppose $\kappa(f)\le1/15$. Then $\operatorname{Gal}(C/B)$ acts
transitively on the markings. For $3\le g\le5$ the nodes form a single
orbit, and for $g=3,4$ every node has type two.
\end{proposition}

\begin{proof}
The bound in \eqref{arith} increases with $j$ on $[2,g+1]$. For $g=3,4,5$
its minimum is $1/21$, $1/24$ and $2/55$, respectively. Each exceeds
$1/30$, so \eqref{eq:orbit} and $0<\kappa(f)\le1/15$ force a single
orbit of nodes. For $g=3,4$ the bound at $j=3$ exceeds $1/15$, so every
node has type two.

Suppose the action on the markings is not transitive. By Lemma~\ref{trans},
\[
 \frac1{15}\ge\kappa(f)\ge\frac{g-1}{6(2g-1)}
 =\frac1{15}+\frac{g-3}{30(2g-1)}.
\]
Thus $g=3$ and $\kappa(f)=1/15$. The two sides of any node $Q$ carry
two and six markings, so its stabilizer preserves both branches.
By \eqref{eq:orbit} and \eqref{eq:order}, we have $r\le2$, $s\le6$ and
\[
 \frac{a_Q}{|\operatorname{Gal}(C/B)_Q|}=\frac74\,\kappa(f)=\frac7{60},
 \qquad
 \frac{7\operatorname{lcm}(r,s)}{60}\in\mathbb Z_{>0}.
\]
Since $\gcd(7,60)=1$, we have $60\mid\operatorname{lcm}(r,s)$,
contradicting $\operatorname{lcm}(r,s)\le rs\le2\cdot6=12$.
\end{proof}

\subsection{The minimum number of markings on a tail}

Let $Q$ be the unique node on $E$ and choose $Q$ as the
representative of its orbit in $\mathcal N$. Then $j_Q=p$ and
$q=2g+2-p$.
Since $j_P(2g+2-j_P)\ge pq\ge4g$ for $P\in\mathcal N$,
\eqref{eq:orbit} gives
\[
 \kappa(f)\ge\left(\frac32-\frac{2(2g+1)}{pq}\right)\Psi
 \ge\frac{g-1}{2g}\Psi.
\]
Solving for $\Psi$ gives
\begin{equation}\label{budget}
 \Psi\le\frac{15\kappa(f)}{M_p},\qquad
 M_p:=\frac{45}{2}-\frac{30(2g+1)}{pq}.
\end{equation}

\begin{proposition}\label{first}
If $\kappa(f)\le1/15$, then $p\le5$ and
\[
 M_p\le\frac1\Psi\le\operatorname{lcm}(u,v)\le15.
\]
\end{proposition}

\begin{proof}
The action on the markings is transitive by Proposition~\ref{prop:small-volume}.
Combining Corollary~\ref{cor:quotient} and Proposition~\ref{jac} with
\eqref{budget} gives
\[
 \frac1{15}\le\frac1{\operatorname{lcm}(u,v)}\le\Psi
 \le\frac{15\kappa(f)}{M_p}\le\frac1{M_p}.
\]

Suppose $p\ge6$. Since $p\le g+1$ and $M_p\le15$, we have
\[
 12(g-2)=6(2g-4)\le pq\le4(2g+1),\qquad\text{hence}\qquad 5\le g\le7.
\]
At $j=6$, \eqref{arith} gives $8/99$ for $g=5$ and $23/312$ for $g=6$,
both exceeding $1/15$. Thus $g=7$, so $pq=60$ and $(p,q)=(6,10)$.
Since $p<q$, the stabilizer of $Q$ preserves both branches.
By \eqref{eq:orbit} and \eqref{eq:order},
\[
 60\le\frac4{\kappa(f)}
 \le\frac{|\operatorname{Gal}(C/B)_Q|}{a_Q}
 \le\operatorname{lcm}(r,s)\le rs\le60.
\]
Thus $r=6$ and $s=10$, contradicting $\operatorname{lcm}(6,10)=30$.
\end{proof}

\begin{remark}
If $\kappa(f)\le1/15$ and $w<M_p$, then $w\Psi<1$ by \eqref{budget}.
Thus every quotient as in Lemma~\ref{ratios} is constant on $C$, with
the same value for every marking. The resulting proportionality of
sections persists even where the denominator vanishes.
\end{remark}

\subsection{Tails with two markings}

Suppose $p=2$. Every node of type two cuts off a tail, since the side
carrying the two markings is a stable three-pointed rational curve,
hence irreducible. On any such tail, put the markings at $\infty$ and $1$
and the node at $0$. The other $2g$ markings specialize to $0$.
Subtracting the mean $1/(2g+1)$ from these $2g+1$ finite
coordinates, we obtain the specialization of \eqref{center}
\[
 \left(y-\frac{2g}{2g+1}\right)\left(y+\frac{1}{2g+1}\right)^{2g}
 =y^{2g+1}-\frac{g}{2g+1}y^{2g-1}
 -\frac{2g(2g-1)}{3(2g+1)^2}y^{2g-2}+\cdots.
\]
In particular, $c_2c_3\ne0$ at either marking. If $\kappa(f)\le1/15$,
transitivity then gives $c_2c_3\ne0$ at every marking on the generic fiber.

Let $E'$ be the component meeting $E$ at $Q$.

\begin{lemma}\label{lem:adjacent}
Suppose that $p=2$, $3\le g\le5$ and $\kappa(f)\le1/15$.
Then $\Psi=2g/(4g^2-1)$. On $E'$ we may take $Q=0$ and the markings
to be $\infty$ and the $(2g-1)$-st roots of unity.
\end{lemma}

\begin{proof}
All nodes are conjugate to $Q$ by Proposition~\ref{prop:small-volume},
so they all have type two. Since $2<q=2g$, the stabilizer of $Q$
preserves both branches. With $r,s$ as in Lemma~\ref{lem:node-bound}
for $E,E'$, respectively, \eqref{eq:orbit} and \eqref{eq:order} give
\[
 2g<\frac{30(g-1)}{2g+1}
 \le\frac{|\operatorname{Gal}(C/B)_Q|}{a_Q}
 \le\operatorname{lcm}(r,s).
\]
Since $r\le2$ and $s\le2g$, we must have $r=2$ and $s$ odd with $s>g$.
By \eqref{eq:order}, $2s\,a_Q/|\operatorname{Gal}(C/B)_Q|$ is a
positive integer less than $2$, hence equals $1$. Thus
\eqref{eq:orbit} gives $\Psi=2g/(s(2g+1))$.

On $E'$ a generator of the stabilizer fixes $Q$ and one other point.
Every other orbit has length $s$. By stability there is such an orbit
of special points. It consists of markings, since $s$ nodes would
account for $2s>2g$ markings. Since $0<2g-s<s$, the remaining
$2g-s$ markings lie at or beyond the second fixed point.
If this point were a node, the side away from $Q$ would carry
exactly two markings, since all nodes have type two and the side
containing $Q$ already carries at least $s+2$ markings. But $2g-s$
is odd. The fixed point is therefore a marking, so $s=2g-1$. In a coordinate with $Q=0$
and this marking at $\infty$, the generator acts by multiplication
by a primitive $s$-th root of unity. We may rescale the coordinate
so that the orbit contains $1$.
\end{proof}

\begin{lemma}\label{lem:two-orbit}
Suppose that $p=2$, $g\ge6$ and $\kappa(f)\le1/15$.
Then the nodes of type two form a single orbit and $\Psi=1/7$.
\end{lemma}

\begin{proof}
Since $M_2=15(g-1)/(2g)>6$, we have $6\Psi<1$ by \eqref{budget}.
By Lemma~\ref{ratios} the quotients
\[
 \frac{c_3^2}{c_2^3},\qquad \frac{c_4}{c_2^2},\qquad
 \frac{c_5}{c_2c_3},\qquad \frac{c_6}{c_2^3}
\]
are constant. After normalizing $c_2=1$, all coefficients through
$c_6$ are therefore constant. Thus $u=2$ and $v\ge7$, so
Proposition~\ref{jac} forces $v=7$ and $g\ge9$.

Fix a marking $i$. Since $c_7$ varies in the normalized coordinate,
the quotient $c_7/(c_2^2c_3)$ induces a nonconstant morphism
\[
 \varphi\colon C/\operatorname{Gal}(C/B)_i\longrightarrow\mathbb P^1.
\]
By Lemma~\ref{ratios} and \eqref{budget}, using $g\ge9$, we have
\[
 1\le\deg\varphi\le7\Psi\le\frac{14g}{15(g-1)}
 <1+\frac1{2g+1}.
\]
The last inequality is equivalent to $g^2-7g-15>0$.
Thus $\deg\varphi=1$, so $\varphi$ is an isomorphism.

By transitivity it suffices to consider tails with two markings,
one of which is $i$. The polynomial at the start of this subsection
gives the same finite value of $c_7/(c_2^2c_3)$ on each of these
tails. Since $\varphi$ is injective,
the corresponding points of $C$ lie in a single
$\operatorname{Gal}(C/B)_i$-orbit. As only one component of each fiber
carries $i$, the tails, and hence their nodes, are conjugate.

By the degree formula in the proof of Lemma~\ref{ratios},
$\deg\varphi=7\Psi$ precisely when $c_7$ and $c_2^2c_3$ have no
common zero on $C$.
Suppose they have a common zero $t$ and let $m$ be the smaller of
their vanishing orders there. Let $e$ be the ramification index at
$t$ of the quotient map $C\to C/\operatorname{Gal}(C/B)_i$.
Choose $A\in\{c_7,c_2^2c_3\}$ of order $m$ at $t$.
By Lemma~\ref{ratios}, some $c_j(t)$ is nonzero. Since the invariant
function $A^j/c_j^7$ descends to the quotient, we have
\[
 \operatorname{ord}_t(A^j/c_j^7)=jm\in e\mathbb Z_{>0},\qquad
 \frac me\ge\frac1j\ge\frac1{2g+1}.
\]
The vanishing orders are constant on the orbit of $t$, since local
centered coordinates differ by a unit. The quotient map is Galois,
so this orbit consists of $|\operatorname{Gal}(C/B)_i|/e$ points.
Cancelling the common zeros on this orbit gives
\[
 1=\deg\varphi
 \le\frac{7\deg L_i}{|\operatorname{Gal}(C/B)_i|}-\frac me
 \le7\Psi-\frac1{2g+1}<1,
\]
a contradiction. Hence $7\Psi=\deg\varphi=1$.
\end{proof}

\begin{proposition}\label{prop:two-markings}
If $p=2$, then $\kappa(f)>1/15$.
\end{proposition}

\begin{proof}
Suppose that $\kappa(f)\le1/15$. For $3\le g\le5$,
Lemma~\ref{lem:adjacent} gives $(2g-1)\Psi<1$. Since $c_2c_3\ne0$
on the generic fiber, Lemma~\ref{ratios} gives an identity of sections
\[
 c_{2g-1}=\lambda c_2^{g-2}c_3,\qquad \lambda\in\mathbb C.
\]
At the marking $\infty$ on $E'$, contracting $E$ sends its two
markings to $0$. The other finite markings are the $(2g-1)$-st roots
of unity, so their sum is zero and \eqref{center} becomes
$y^2(y^{2g-1}-1)$.
Thus $c_2=c_3=0$ and $c_{2g-1}=-1$, contradicting the identity.

Suppose $g\ge6$. By Lemma~\ref{lem:two-orbit}, $\Psi=1/7$.
By \eqref{eq:orbit} and Lemma~\ref{lem:node-bound}, the contribution
of the orbit of $P$ to $\kappa(f)-\frac{g-1}{2g}\Psi$ satisfies
\[
 \frac{a_P}{|\operatorname{Gal}(C/B)_P|}
 \left(\frac{j_P(2g+2-j_P)}{2g}-2\right)
 \ge\frac1{2g}-\frac2{j_P(2g+2-j_P)}\ge0.
\]
If $j_P\ge3$ for some $P$, then $j_P(2g+2-j_P)\ge3(2g-1)\ge5g$.
This alone gives
\[
 \kappa(f)\ge\frac{g-1}{14g}+\frac1{10g}
 =\frac1{14}+\frac1{35g}>\frac1{15}.
\]
Thus all nodes have type two and form a single orbit by
Lemma~\ref{lem:two-orbit}. Since $2<2g$, the stabilizer of $Q$
preserves both branches. By \eqref{eq:orbit} and \eqref{eq:order},
\[
 \frac{a_Q}{|\operatorname{Gal}(C/B)_Q|}=\frac{2g+1}{28g},
 \qquad
 \frac{(2g+1)\operatorname{lcm}(r,s)}{28g}\in\mathbb Z_{>0}.
\]
Since $\gcd(2g+1,4g)=1$, we have $4g\mid\operatorname{lcm}(r,s)$.
But $\operatorname{lcm}(r,s)\le rs\le4g$, so $r=2$ and $s=2g$,
contradicting $\operatorname{lcm}(2,2g)=2g$.
\end{proof}

\subsection{Tails with at least three markings}

Suppose $p\ge3$. Choose $x$ on $E$ with $Q=\infty$ and the $p$
markings summing to zero. Their monic polynomial is
\[
 G(x)=x^p+a_2x^{p-2}+\cdots+a_p.
\]
At a root $z$, use $1/(z-x)$ to send $z$ to infinity and $Q$ to zero.
After contraction onto $E$ the finite coordinates are $1/(z-z')$ for
$z'\ne z$ and $q$ zeros. For their elementary symmetric functions
$e_j=e_j(z)$, with $e_0=1$, Taylor expansion gives
\[
 \sum_{j=0}^{p-1}e_j h^j
 =\prod_{z'\ne z}\left(1+\frac{h}{z-z'}\right)
 =\frac{G(z+h)}{hG'(z)},\qquad
 e_j=\frac{G^{(j+1)}(z)}{(j+1)!\,G'(z)}.
\]
Centering by $y=1/(z-x)-t$, where $t=e_1/(2g+1)$, we obtain from \eqref{center}
\begin{equation}\label{eq:tail-polynomial}
 (y+t)^q\prod_{z'\ne z}\left(y+t-\frac1{z-z'}\right)
 =\sum_{j=0}^{p-1}(-1)^j e_j(y+t)^{2g+1-j}.
\end{equation}

\begin{lemma}\label{lem:odd-coefficients}
If $p\ge3$ and $\kappa(f)\le1/15$, then $p=3$ or $4$, and
$c_3=c_5=0$ at every marking.
\end{lemma}

\begin{proof}
Since $j_Q=p\ge3$, Propositions~\ref{prop:small-volume} and~\ref{first}
give $g\ge5$ and $p\le5$. If $u>2$, then $c_2$ vanishes identically
at every marking by Corollary~\ref{cor:quotient}. Specializing this
section at each root $z$ in \eqref{eq:tail-polynomial} yields
\[
 0=c_2=e_2-\frac{g}{2g+1}e_1^2
 =\frac{P(z)}{12(2g+1)G'(z)^2},
 \qquad P=2(2g+1)G'G'''-3g(G'')^2.
\]
Thus $G\mid P$ since the roots of $G$ are simple. For $p=5$, the
leading term of $P$ is $600x^6$ and the $x^5$ term vanishes, so
$P/G=600x$. Equating the indicated coefficients to zero in order gives
\[
\begin{array}{@{}l@{\qquad}l@{\qquad}c@{\qquad}l@{}}
 &\text{Remainder}&\text{Powers of }x&\text{Conditions}\\[3pt]
 p=3 &P &x^2&36(1-g)=0\\[2pt]
 p=4 &P-48(4-g)G &x^2,x,1&(g-1)a_2=(g-1)a_3=(g-4)a_4=0\\[2pt]
 p=5 &P-600xG &x^4,x^3,x^2,x&(2g-3)a_2=(2g-3)a_3=(g-2)a_4=a_5=0
\end{array}
\]
For $g\ge5$ the first row is impossible, and the other rows force
$a_2=\cdots=a_p=0$, contradicting the simplicity of the roots of $G$.

Thus $u=2$. Since $M_p$ increases with $p$ for $p\le g+1$,
Propositions~\ref{first} and~\ref{jac} give
\[
 10<M_3=\frac{25}{2}-\frac{20}{2g-1}\le M_p\le\operatorname{lcm}(2,v),
 \qquad 2+v\le\frac{10g}{g+1}<10.
\]
For $v\le6$ we would have $\operatorname{lcm}(2,v)\le10$.
Thus $v=7$ and $g\ge9$, whence
\[
 M_p\le\operatorname{lcm}(2,7)=14
 <\frac{33}{2}-\frac{24}{2g-3}=M_5.
\]
This excludes $p=5$. Since $7\Psi\le7/M_p<1$ and $c_7\not\equiv0$,
Lemma~\ref{ratios} in weight seven gives
\[
 c_2^2c_3=\lambda c_7,\qquad c_2c_5=\mu c_7,\qquad
 \lambda,\mu\in\mathbb C.
\]
After normalizing $c_2=1$, the left sides are constant while $c_7$
varies. Hence $\lambda=\mu=0$, so $c_3=c_5=0$ identically.
\end{proof}

\begin{proposition}\label{prop:more-markings}
If $p\ge3$, then $\kappa(f)>1/15$.
\end{proposition}

\begin{proof}
Suppose $\kappa(f)\le1/15$. By Lemma~\ref{lem:odd-coefficients},
$p\le4$ and $c_3=c_5=0$. Since only $p-1$ finite coordinates are
nonzero before centering, $e_j=0$ for $j\ge4$. Using $e_1=(2g+1)t$ in
\eqref{eq:tail-polynomial} gives
\begin{align*}
 c_3&=-2\binom{2g+1}{3}t^3+(2g-1)te_2-e_3,\\
 c_5&=-4\binom{2g+1}{5}t^5+\binom{2g-1}{3}t^3e_2-\binom{2g-2}{2}t^2e_3.
\end{align*}
Eliminating $t^5$ gives
\[
 0=\frac{15c_5}{2(g-1)(2g-3)}-\frac32t^2c_3
 =t^2\big((2g-1)te_2-6e_3\big).
\]
For $t=0$ we have $e_3=-c_3=0$. Thus $6e_3=(2g-1)te_2$ at every
root of $G$. Substituting the derivative formulas and clearing denominators gives
\[
 G\mid 3(2g+1)G'G^{(4)}-(2g-1)G''G'''.
\]
The leading terms on the right are $-36(2g-1)x$ for $p=3$ and
$576x^3$ for $p=4$. In either case the polynomial is nonzero of degree
less than $p$, contradicting divisibility by $G$.
\end{proof}

\begin{proof}[Proof of Theorem~\ref{thm:main}]
By Proposition~\ref{prop:modular}, $\operatorname{vol}(\mathcal F)=\kappa(f)$.
For $g=2$ the bound follows from Liu--Tan
\cite[Theorems~1.1 and~1.2]{LT22}. For $g\ge3$, Propositions~\ref{prop:two-markings}
and~\ref{prop:more-markings} give $\kappa(f)>1/15$ for every $p\ge2$.
\end{proof}

\par


\smallskip
\begin{thebibliography}{HJLL26}

\bibitem[Bru04]{Bru04}
M.~Brunella, \emph{Birational Geometry of Foliations}, Publica\c c\~oes
Matem\'aticas do IMPA, Instituto de Matem\'atica Pura e Aplicada,
Rio de Janeiro, 2004. See also the
\href{https://doi.org/10.1007/978-3-319-14310-1}{2015 Springer edition}.

\bibitem[Cas21]{Cas21}
P.~Cascini, \emph{New directions in the Minimal Model Program},
Boll. Unione Mat. Ital. \textbf{14} (2021), 179--190.
\href{https://doi.org/10.1007/s40574-020-00250-9}{doi:10.1007/s40574-020-00250-9}.

\bibitem[CH88]{CH88}
M.~Cornalba and J.~Harris,
\href{https://www.numdam.org/item/ASENS_1988_4_21_3_455_0/}{\emph{Divisor
classes associated to families of stable varieties, with applications to
the moduli space of curves}}, Ann. Sci. \'Ecole Norm. Sup. (4)
\textbf{21} (1988), 455--475.

\bibitem[Fed14]{Fed14}
M.~Fedorchuk,
\href{https://doi.org/10.1007/s00209-013-1201-6}{\emph{Moduli spaces of
hyperelliptic curves with $A$ and $D$ singularities}},
Math. Z. \textbf{276} (2014), 299--328.
Numbering follows \href{https://arxiv.org/pdf/1007.4828v2#page=12}{arXiv:1007.4828v2}.

\bibitem[GP21]{GP21}
T.~Gehrunger and R.~Pink, \emph{Reduction of hyperelliptic curves
in characteristic $\ne2$}, preprint (2021),
\href{https://arxiv.org/pdf/2112.05550}{arXiv:2112.05550}.

\bibitem[GHL26]{GHL26}
Z.~Guo, B.~Hu and X.~L\"u, \emph{The volume of foliated surfaces with
geometric genus one}, preprint (2026),
\href{https://arxiv.org/pdf/2610.19788v1#page=2}{arXiv:2610.19788v1}.

\bibitem[HL21]{HL21}
C.~D.~Hacon and A.~Langer,
\href{https://doi.org/10.1515/crelle-2020-0009}{\emph{On birational
boundedness of foliated surfaces}}, J. Reine Angew. Math.
\textbf{770} (2021), 205--229.
Numbering follows \href{https://arxiv.org/pdf/1910.07709v3#page=2}{arXiv:1910.07709v3}.

\bibitem[HM06]{HM06}
C.~D.~Hacon and J.~McKernan,
\href{https://arxiv.org/pdf/math/0504327}{\emph{Boundedness of
pluricanonical maps of varieties of general type}}, Invent. Math.
\textbf{166} (2006), 1--25.

\bibitem[HMX14]{HMX14}
C.~D.~Hacon, J.~McKernan and C.~Xu,
\href{https://doi.org/10.4007/annals.2014.180.2.3}{\emph{ACC for log
canonical thresholds}}, Ann. of Math. (2) \textbf{180} (2014), 523--571.

\bibitem[HJLL26]{HJLL26}
J.~Han, J.~Jiao, M.~Li and J.~Liu,
\href{https://doi.org/10.1090/tran/9740}{\emph{Volume of algebraically
integrable foliations and locally stable families}}, Trans. Amer. Math.
Soc. \textbf{379} (2026), 6809--6832.
Numbering follows \href{https://arxiv.org/pdf/2406.16604v1#page=3}{arXiv:2406.16604v1}.

\bibitem[LRS13]{LRS13}
R.~Lercier, C.~Ritzenthaler and J.~Sijsling,
\href{https://doi.org/10.2140/obs.2013.1.463}{\emph{Fast computation of
isomorphisms of hyperelliptic curves and explicit Galois descent}},
in \emph{Tenth Algorithmic Number Theory Symposium}, Open Book Ser.
\textbf{1} (2013), 463--486.

\bibitem[Liu06]{Liu06}
Q.~Liu, \href{https://doi.org/10.1112/S0010437X05001557}{\emph{Stable
reduction of finite covers of curves}}, Compos. Math.
\textbf{142} (2006), 101--118.
Numbering follows \href{https://arxiv.org/pdf/math/0412075#page=10}{arXiv:math/0412075}.

\bibitem[Liu12]{Liu12}
X.-L.~Liu, \emph{The modular invariants of fibrations}, Ph.D. thesis,
East China Normal University, 2012.

\bibitem[LT22]{LT22}
X.-L.~Liu and S.-L.~Tan,
\href{https://doi.org/10.1515/crelle-2022-0014}{\emph{On the sharp lower
bounds of modular invariants and fractional Dehn twist coefficients}},
J. Reine Angew. Math. \textbf{787} (2022), 163--195.

\bibitem[L\"u25]{Lu25}
X.~L\"u, \href{https://doi.org/10.1142/S0129167X2550003X}{\emph{Unboundedness
of foliated varieties}}, Internat. J. Math. \textbf{36} (2025),
no.~6, 2550003, 9~pp.

\bibitem[LT24]{LT24}
X.~L\"u and S.-L.~Tan, \emph{The Poincar\'e problem for a foliated
surface}, preprint~(2024),\\
\href{https://arxiv.org/pdf/2404.16293v2}{arXiv:2404.16293v2}.

\bibitem[McQ08]{McQ08}
M.~McQuillan,
\href{https://doi.org/10.4310/PAMQ.2008.v4.n3.a9}{\emph{Canonical models
of foliations}}, Pure Appl. Math. Q. \textbf{4} (2008), 877--1012.

\bibitem[Olv99]{Olv99}
P.~J.~Olver, \emph{Classical Invariant Theory}, London Math. Soc.
Student Texts \textbf{44}, Cambridge University Press, Cambridge, 1999.
\href{https://doi.org/10.1017/CBO9780511623660}{doi:10.1017/CBO9780511623660}.

\bibitem[Olv15]{Olv15}
P.~J.~Olver,
\href{https://www.lms.ac.uk/sites/default/files/3.%20Olver%20-%20Modern%20Developments%20in%20the%20Theory%20and%20Applications%20of%20Moving%20Frames.pdf#page=22}{\emph{Modern
developments in the theory and applications of moving frames}},
London Math. Soc. Impact150 Stories \textbf{1} (2015), 14--50.

\bibitem[PS19]{PS19}
J.~V.~Pereira and R.~Svaldi,
\href{https://api.algebraicgeometry.nl/Article/19097/2019-4-021.pdf#page=17}{\emph{Effective
algebraic integration in bounded genus}}, Algebr. Geom. \textbf{6}
(2019), 454--485.
\href{https://doi.org/10.14231/AG-2019-021}{doi:10.14231/AG-2019-021}.

\bibitem[Sei68]{Sei68}
A.~Seidenberg,
\href{https://doi.org/10.2307/2373435}{\emph{Reduction of singularities
of the differential equation $A\,dy=B\,dx$}}, Amer. J. Math.
\textbf{90} (1968), 248--269.

\bibitem[Tak06]{Tak06}
S.~Takayama,
\href{https://doi.org/10.1007/s00222-006-0503-2}{\emph{Pluricanonical
systems on algebraic varieties of general type}}, Invent. Math.
\textbf{165} (2006), 551--587.

\bibitem[Tan10]{Tan10}
S.-L.~Tan, \href{https://math.ac.vn/uploads/files/1001159.pdf}{\emph{Chern
numbers of a singular fiber, modular invariants and isotrivial families
of curves}}, Acta Math. Vietnam. \textbf{35} (2010), 159--172.

\bibitem[Tsu07]{Tsu07}
H.~Tsuji, \href{https://ir.library.osaka-u.ac.jp/repo/ouka/all/6697/}{\emph{Pluricanonical
systems of projective varieties of general type II}}, Osaka J. Math.
\textbf{44} (2007), 723--764.

\bibitem[Xia87]{Xia87}
G.~Xiao, \href{https://doi.org/10.1007/BF01450841}{\emph{Fibered
algebraic surfaces with low slope}}, Math. Ann. \textbf{276}
(1987), 449--466.

\end{thebibliography}
\end{document}